\documentclass[11pt]{elsarticle}
\usepackage[a4paper,margin=27mm]{geometry}
\usepackage[T1]{fontenc}
\usepackage{lmodern}
\usepackage{amsmath,amssymb,amsthm,booktabs,needspace}
\usepackage{enumerate}
\usepackage{microtype}
\usepackage{xurl}
\usepackage[hidelinks]{hyperref}
\usepackage{tikz}
\usetikzlibrary{backgrounds,patterns}
\newtheorem{theorem}{Theorem}[section]
\newtheorem{lemma}[theorem]{Lemma}
\newtheorem{proposition}[theorem]{Proposition}
\newtheorem{corollary}[theorem]{Corollary}
\newtheorem{definition}[theorem]{Definition}
\newtheorem{conjecture}[theorem]{Conjecture}
\newtheorem{observation}[theorem]{Observation}
\newtheorem{remark}[theorem]{Remark}
\newcommand{\A}{\mathcal A}
\newcommand{\G}{\mathcal G}
\newcommand{\D}{\mathcal D}

\newcommand{\R}{\mathcal R}
\newcommand{\B}{\mathcal B}
\newcommand{\N}{\mathcal N}
\newcommand{\bd}{\partial}
\newcommand{\e}{\mathbf e}
\newcommand\arXiv[1]{{\sl arXiv:\/}{\bf #1}}
\newcommand\DOI[1]{{DOI:#1}}

\begin{document}

\begin{frontmatter}
\title{$P$-stability outside fully graphic regions}

\author[renyi]{Péter L. Erdős}
\author[renyi,sztaki]{István Miklós}
\address[renyi]{HUN-REN Alfréd Rényi Institute of Mathematics, Reáltanoda u 13--15 Budapest, 1053 Hungary}%\\
\address[sztaki]{HUN-REN SZTAKI, Lágymányosi u 11 Budapest, 1111 Hungary\\
\texttt{$<$erdos.peter,miklos.istvan$>$@renyi.hu}}

\begin{abstract}
We disprove a conjecture of Erd\H{o}s, Mikl\'os and Soukup on the existence of a common polynomial bound for all $P$-stable simple degree-sequence regions. The counterexamples exclude both zero and full degrees. For every real $\alpha>2$, we show that there is a sparse $P$-stable simple region whose downward perturbation ratios are bounded by $n^\alpha$, with the maximum ratio asymptotic to $n^\alpha$ along an infinite sequence of lengths. A key tool is a bound of the form $\exp(c\sqrt{n+e})$ on the upward perturbation ratio of every graphic degree sequence with $n$ entries and $e$ edges. We also investigate the relation between perturbation ratios and the distance from non-graphic degree sequences, showing that even a growing distance need not prevent superpolynomial ratios.
\end{abstract}

\end{frontmatter}

\section{Introduction and notation}
Generating uniformly random graphs with a prescribed degree sequence
is a fundamental and long-standing problem in graph theory. One natural
approach is the Markov chain Monte Carlo (MCMC) method. The \textbf{Jerrum--Sinclair Markov chain} \cite{JS90} provided an early approach in which \textbf{$P$-stability} plays an important role. Jerrum, McKay and Sinclair \cite{JMS92} identified broad $P$-stable families of degree sequences in 1992, using a polynomially equivalent definition of $P$-stability. Several equivalent formulations of $P$-stability are discussed in the Appendix of \cite{ems}.

A second MCMC approach is the \textbf{switch Markov chain}, introduced for binary matrices with prescribed margins by Rao, Jana and Bandyopadhyay \cite{RJB}.
A unified result of Erd\H{o}s, Greenhill, Mezei, Mikl\'os, Solt\'esz and  Soukup \cite{switch} established rapid mixing for $P$-stable families. More recently, Fu, Qin and Wang \cite{AI1} reported polynomial mixing for arbitrary feasible binary fixed margins (equivalently, bipartite degree sequences), while \cite{AI2} addresses every graphic degree sequence of a simple undirected graph. Formalizations in Lean have been reported
for the main mixing results. These developments concern mixing times;
our questions concern the enumeration of nearby degree sequences.

The notion of $P$-stability also arises in other settings, including \emph{network anonymity}. (See for example \cite{solas1, solas2}.)

Directly establishing $P$-stability can be difficult because it involves comparing numbers of graph realizations. Erd\H{o}s, Mikl\'os and Soukup \cite{ems} introduced \textbf{fully graphic} degree-sequence regions as a way to study this counting property through graphicality, an existence property. The connections were extended in \cite{full, fullbip}. Here we investigate the limitations of uniform perturbation bounds, both for $P$-stable simple regions and for sequences at a prescribed distance from the non-graphic set.

We consider finite simple undirected graphs on a fixed labelled vertex
set $V=\{v_1,\ldots,v_n\}$. For an integer vector
$D=(d_1,\ldots,d_n)$, let $\mathcal G(D)$ be the set of simple graphs on
$V$ in which vertex $v_i$ has degree $d_i$ for each $i$, and put
$g(D)=|\mathcal G(D)|$. We call $D$ graphic if $g(D)>0$ and non-graphic
otherwise. When specifying a degree-sequence region, we use non-increasing vectors.
Permuting coordinates preserves realization counts and perturbation
ratios, so we may also work with labelled vectors in the proofs.

For a graphic degree sequence $D$, define its \textbf{upward} and \textbf{downward perturbation ratios} by
\begin{align}
\bd^{++}(D)&=\frac{1}{g(D)}\sum_{1\le i<j\le n}g(D+\e_i+\e_j); \label{eq:bound1}\\
\bd^{--}(D)&=\frac{1}{g(D)}\sum_{1\le i<j\le n}g(D-\e_i-\e_j). \label{eq:bound2}
\end{align}
Here $\e_i$ denotes the $i$th coordinate unit vector and invalid or non-graphic vectors have count zero. The downward ratio is the convention in \cite{ems}. If $\overline D=(n-1-d_i)_{i=1}^n$, graph complementation gives $\bd^{++}(D)=\bd^{--}(\overline D)$.
\begin{definition}\label{def:stable}
A family $\mathcal F$ of degree sequences is \textbf{$P$-stable} if some polynomial $p$ satisfies $\bd^{++}(D)\le p(n)$ for every graphic degree sequence $D\in\mathcal F$ of length $n$.
\end{definition}
\begin{remark}
The equivalent definition using \eqref{eq:bound2} follows from the Appendix of \cite{ems}, via mixed perturbations. The comparison gives polynomial bounds, not an equality of optimal exponents.
\end{remark}

\begin{definition}\label{def:region}
For integers $n>c_1\ge c_2\ge0$ and even $\Sigma$, define
\begin{equation}\label{eq:slice}
 \D(n,\Sigma,c_1,c_2)=\{D\in\mathbb Z^n:c_1\ge d_1\ge\cdots\ge d_n\ge c_2,\ \textstyle\sum_i d_i=\Sigma\}.
\end{equation}
A \textbf{simple degree-sequence region} is a union of such sets selected by a property of the four parameters. It is a \textbf{very simple region} if it is a union of sets
$$
\D(n,c_1,c_2)=\bigcup_{\Sigma}\D(n,\Sigma,c_1,c_2),
 $$
the union taken over all even $\Sigma$, selected by a property of $n,c_1,c_2$ alone. It is \textbf{fully graphic} if all its members are graphic.
\end{definition}
A simple degree-sequence region need not be fully graphic: it may
contain both graphic and non-graphic sequences. Full graphicality is
particularly useful because it supplies a sufficient condition for
$P$-stability, as illustrated by the following result:
\begin{theorem}[{\cite[Theorem 1.3]{full}}]\label{th:fully}
If the slice $\D(n,\Sigma,c_1,c_2)$ is fully graphic, then $\partial^{++}(D)\leq 3n^{13}$ for every $D\in\D(n,\Sigma,c_1,c_2)$.
\end{theorem}

\noindent
Testing either perturbation inequality directly requires comparing
realization counts for the original degree sequence and up to
$\binom{n}{2}$ distinct perturbations. Such counting problems
can be difficult. In contrast, graphicality of an individual degree
sequence can be tested using the Erd\H{o}s--Gallai inequalities.
Moreover, full graphicality of a parameter slice can be tested on a
canonical extremal sequence; see \cite[Theorem 2.5]{ems}.

\bigskip\noindent
As mentioned earlier, the introduction of fully graphic degree-sequence regions was motivated by the difficulty of establishing $P$-stability directly. But finding the correct notion for full graphicality was not easy. Restricting attention to regions determined by the length, degree bounds and degree sum made it possible to formulate this relationship meaningfully.

The converse direction proved more delicate. Theorem 5.8 of \cite{ems} established that the presence of non-graphic sequences in a very simple region can, under suitable enlargement conditions, force a failure of $P$-stability in a larger region. Subsequent work \cite{full} extended the sufficient conditions for $P$-stability to fully graphic simple regions and investigated the extent to which converse statements hold.

\medskip\noindent
The starting point of these studies is the authors of \cite{ems} to the following conjecture:
\begin{conjecture}[{\cite[Conjecture 6.1]{ems}} (restated)] \label{th:conj}
There exists a polynomial $p^*$ such that for every $P$-stable family $\mathcal F$ (or, more restrictively, every $P$-stable simple region),
$$
 \bd^{--}(D)\le p^*(|D|)
$$
for all but finitely many graphic $D\in\mathcal F$. The finite exceptional set may depend on the family.
\end{conjecture}
\noindent The original formulation of this conjecture did not explicitly exclude universal or isolated vertices. The counterexamples in this paper avoid such vertices: all their degrees lie in $[1,n-2]$.

\bigskip\noindent
The main goals of this paper is to study the general structure and properties of the $P$-stable simple degree sequence regions. We consider three related questions. three related questions: whether a universal polynomial perturbation bound exists across all $P$-stable simple regions, how frequently non-graphic sequences occur within sparse regions, and whether their proximity to graphic sequences governs the growth of perturbation ratios. Our results show that these properties, although related, impose substantially different restrictions on the enumeration of neighbouring degree sequences.

We exhibit two constructions of $P$-stability and perturbation ratios. The first one, in Section \ref{sec:two}, provides an infinite collection of sparse $P$-stable degree sequences, such that there exists no universal upper bound on the  \textbf{upward perturbation ratios}. Consequently, this construction refutes Conjecture \ref{th:conj}.

The second construction, in Section \ref{sec:three}, is another refutation of Conjecture \ref{th:conj}. It defines a collection of sparse $P$-stable simple region with a \emph{prescribed} growth in their \textbf{downward perturbation ratio}, and the maximum of this ratio over the region is asymptotic to a prescribed power $n^\alpha$ along the lengths that occur. The leading term comes from the way these lengths are chosen; the ratio of no individual sequence is computed. It is important to point out that constructions are not related through complementation. In both cases the realizations do not contain degrees zero or $n-1.$

It is useful to recognize that the two separate constructions demonstrate that the phenomenon occurs for both upward and downward perturbations in sparse families of $P$-stable degree sequences, and, by graph complementation, in dense families as well.

These examples make plausible the following problems:
\begin{enumerate}[{\rm (I)}]
\item Can large perturbation ratios be localized near non-graphic degree sequences?
\item Does sufficient distance from non-graphic sequences imply a universal polynomial bound?
\end{enumerate}

In Section \ref{sec:four} and \ref{sec:five} we will investigate the relationship between large perturbation ratios and the proximity of non-graphic degree sequences. Although sufficiently large perturbation ratios can be localized near non-graphic sequences under suitable sparsity assumptions, we show that even a growing distance from all non-graphic sequences of even degree sum does not guarantee a polynomial bound.

\section{The refutation of the universal polynomial conjecture}\label{sec:two}
Our first result presents an infinite family of infinite $P$-stable simple degree regions.
Each region has its own polynomial upper bound on the perturbation ratios, but
there is no common polynomial upper bound for all of them. The regions below are
specified explicitly, at every sufficiently large order.

\begin{theorem}\label{th:main}
There is an absolute constant $C>0$ such that, for every positive integer $k$,
there exists an infinite $P$-stable simple degree region $\mathbb R_k$ satisfying:
\begin{enumerate}[{\rm (1)}]
\item Every degree is between $1$ and $n-2$, and every graphic member has
$n+O_k((\log n)^2)$ edges.
\item For every sufficiently large $n$, there is an explicitly constructed
graphic sequence $D\in\mathbb R_k$ of length $n$ for which
$\bd^{++}(D)=\Omega(n^k)$.
\item Nevertheless, $\bd^{++}(D)=O(n^{Ck+4})$ for all graphic members of
$\mathbb R_k$.
\end{enumerate}
\end{theorem}
\noindent By Theorem~\ref{th:fully}, for $k>13$ the region cannot be
contained in the union of fully graphic simple regions satisfying that theorem.

For a graphic degree vector $D$, write $e(D)=\frac12\sum_i d_i$ for the
number of edges in a realization. We first give the explicit lower-bound
construction, and then prove an upper bound uniform over the entire
corresponding parameter slice.

\subsection{An explicit two-hub lower bound}\label{sec:explicit-two-hub}\label{sec:padding}

\begin{definition}[\textbf{Anti-regular graph}]\label{def:anti}
For $r\ge 2$, let $H_r$ have a clique $U=\{u_1,\ldots,u_r\}$ and an independent set $V=\{v_1,\ldots,v_r\}$. The cross edges are $u_iv_j$ for $i\le j$. Denote its degree sequence by $h_r$.
\end{definition}
This is the \textbf{split graph} where the clique on $U$ and the \textbf{half graph} on $(U,V)$ are combined. Such examples are classical in the study of $P$-stability; see \cite{JMS92} and \cite{half}. The graph $H_r$ has $r^2$ edges, a unique labelled realization, and satisfies
\begin{equation}\label{eq:antiregular-lower}
\bd^{++}(h_r)\ge 2^{r-2}.
\end{equation}
To see uniqueness, the difference between the degree sums on $U$ and $V$ forces $U$ to be a clique and $V$ independent. The cross-edge margins then force the triangular matrix by successive deletion of its full row and singleton column. For the lower bound in \eqref{eq:antiregular-lower}, choose any increasing chain from $1$ to $r$. For consecutive indices $a<b$ in the chain, insert $u_bv_a$; at each intermediate index $i$, delete $u_iv_i$. Only $v_1$ and $u_r$ gain degree. The $2^{r-2}$ choices of intermediate indices give distinct realizations.

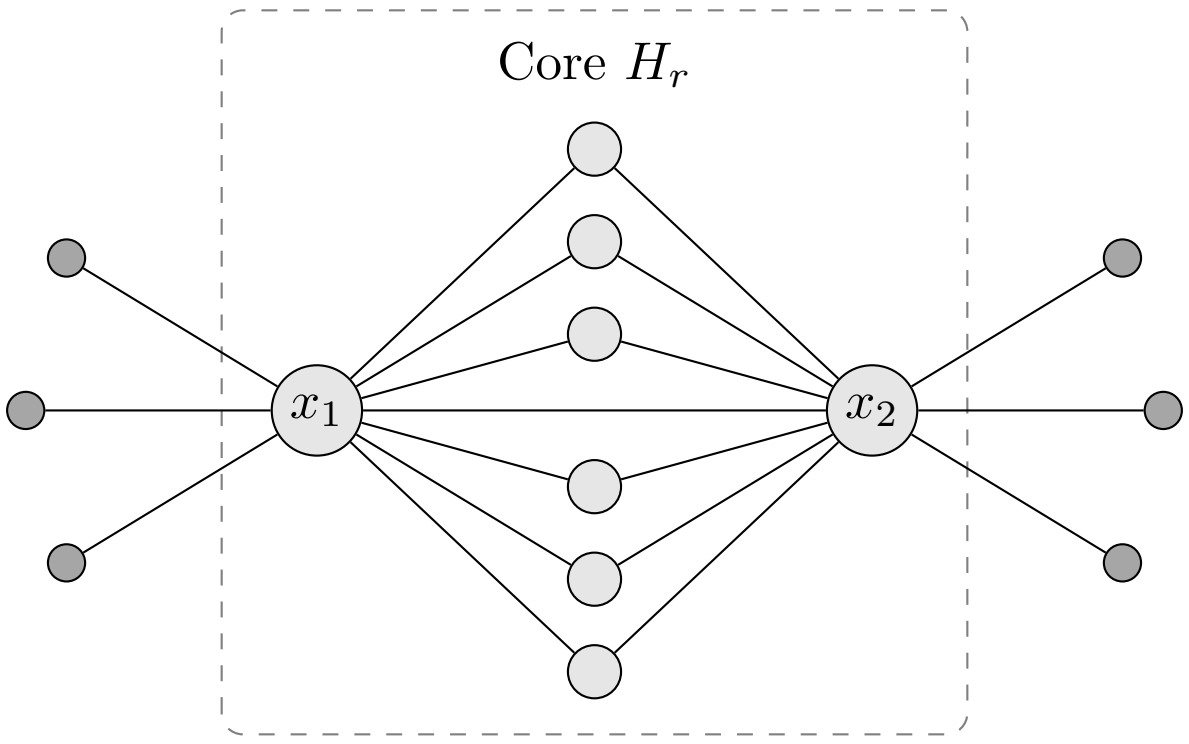
\begin{figure}[ht]
  \centering
  \begin{tikzpicture}[scale=1.8,
      core/.style={draw,circle,fill=gray!20,inner sep=0pt,minimum size=10pt},
      hub/.style={core,minimum size=17pt},
      leaf/.style={draw,circle,fill=gray!70,inner sep=0pt,minimum size=7pt},
      font=\small]
    \node[hub] (x1) at (-1.02,0) {$x_1$};
    \node[hub] (x2) at ( 1.02,0) {$x_2$};
    \foreach \i/\y in {1/0.96,2/0.62,3/0.28,4/-0.28,5/-0.62,6/-0.96}
      \node[core] (h\i) at (0,\y) {};
    \foreach \i/\x/\y in {1/1.94/0.56,2/2.09/0,3/1.94/-0.56} {
      \node[leaf] (left\i)  at (-\x,\y) {};
      \node[leaf] (right\i) at ( \x,\y) {};
    }
    \begin{scope}[on background layer]
      \draw[gray,dashed,rounded corners] (-1.37,-1.19) rectangle (1.37,1.47);
    \end{scope}
    \draw (x1)--(x2);
    \foreach \i in {1,...,6}
      \draw (x1)--(h\i)--(x2);
    \foreach \i in {1,2,3}
      \draw (x1)--(left\i) (x2)--(right\i);
    \node at (0,1.27) {Core $H_r$};
  \end{tikzpicture}
  \caption{The padding construction. The adjacent hubs $x_1,x_2$ form $X$.
    Each is joined to every vertex of the core $H_r$ (center column) and to
    $a$ and $b$ leaves, respectively (three shown per hub). Edges within the core are omitted.}\label{padding}
\end{figure}

The exact count for a particular upward perturbation can be obtained by
padding this core with two adjacent hubs and leaves. The same padding
operation can be applied to an arbitrary graphic core, including one with
zero or full degrees. The hubs are joined to every core vertex and the
leaves are distributed between the hubs; see Figure~\ref{padding}.

\begin{proposition}\label{prop:explicit-two-hub}
Let $r\ge2$ and $n\ge2r+4$, and put $L=n-2r-2$,
$a=\lfloor L/2\rfloor$, $b=\lceil L/2\rceil$, and $s_r=r^2+2r-1$.
There is a labelled degree vector $D_{r,n}$ whose non-increasing
rearrangement belongs to $\D(n,2n+2s_r,n-2,1)$ and for which
\[
  g(D_{r,n})=\binom{L}{a},\qquad
  g(D_{r,n}+\e_{v_1}+\e_{u_r})=\binom{L}{a}\,f_{2r-3},
\]
where $f_0=0$, $f_1=1$, and $f_{j+2}=f_{j+1}+f_j$.
In particular, $\bd^{++}(D_{r,n})\ge f_{2r-3}\ge 2^{r-2}$.
\end{proposition}

\begin{proof}
Use $H_r$ as the core of Figure~\ref{padding}. Join the two hubs
$x_1,x_2$ to each other and to all $2r$ core vertices. Attach $a$
of the $L$ remaining vertices to $x_1$ and the other $b$ to $x_2$.
The resulting degree vector is
\[
 D_{r,n}=(2r+1+a,\,2r+1+b;\,h_r+2\mathbf 1;\,1_L).
\]
Here $h_r + 2\mathbf 1$ denotes componentwise addition of two. Its minimum degree is $1$, and its maximum is $2r+1+b =\lceil(n+2r)/2\rceil\le n-2$, since $a\ge1$, that is, $n\ge2r+4$. The edge count is $r^2+4r+1+L=n+s_r$. The graph is split, with clique
$U\cup\{x_1,x_2\}$ and independent set consisting of $V$ and the leaves.

The two hub degrees sum to $4r+2+L$, which is the right-hand side of
the Erd\H{o}s--Gallai inequality at index $2$. In any realization,
the hub edge contributes at most $2$ to this sum, each core vertex
contributes at most $2$, and each leaf contributes at most $1$.
Equality forces the hub edge, all hub--core edges, and exactly one hub
neighbour at every leaf. It remains to choose the $a$ leaf labels at
$x_1$ and to realize $h_r$ on the core. The same argument applies
after increasing the degrees at $v_1,u_r$, since the hub degrees and
leaf degrees are fixed and every core degree is at least two in both
vectors. As $g(h_r)=1$, the two realization counts are thus
$\binom{L}{a}$ and $\binom{L}{a}g(h_r+\e_{v_1}+\e_{u_r})$.

To compute the latter core count, observe that the difference between
the degree sums on $U$ and $V$ is still $r(r-1)$ after the
perturbation. This forces $U$ to be a clique and $V$ independent in
every perturbed realization. Compare the cross-edges of such a
realization with those of $H_r$. Orient each added edge $u_iv_j$ from
$v_j$ to $u_i$, and each deleted edge $u_iv_j$ from $u_i$ to $v_j$.
All arcs go forward in the order $u_1,v_1,\ldots,u_r,v_r$.
Every vertex has equal indegree and outdegree in the graph of
changed edges, except $v_1$ with one extra outgoing arc and $u_r$
with one extra incoming arc. Following arcs from $v_1$ therefore
gives a path to $u_r$. Removing the path leaves a balanced acyclic
digraph, which has no arcs. Conversely, toggling the pairs along any
directed path from $v_1$ to $u_r$ gives a perturbed realization.

Let $p_j$ be the number of such paths from $v_1$ to $u_j$.
The direct arc gives one path. In each other path the last two arcs
are $u_i\to v_\ell\to u_j$ with $2\le i\le \ell<j$. Hence
\[
 p_j=1+\sum_{i=2}^{j-1}(j-i)p_i.
\]
We have $p_2=1$ and, for $r\ge3$, $p_3=2$; subtracting consecutive instances
of the recurrence gives $p_{j+1}=3p_j-p_{j-1}$ for $3\le j<r$.
The odd-indexed Fibonacci numbers obey the same recurrence and
initial conditions, so $p_r=f_{2r-3}$. Taking only paths built from
the increasing chains in \eqref{eq:antiregular-lower} gives
$p_r\ge2^{r-2}$.
\end{proof}

\subsection{An exponential bound in the square root of the core size}
\label{sec:core-bound}

We need a bound on the perturbation ratios of small cores that is stronger
than an estimate obtained by counting all graphs of a given size. The
following estimate also allows a perturbation of two units at a single
coordinate, which will be useful in the sparse-region argument.

\begin{lemma}\label{lem:core-exp}
There is an absolute constant $c>0$ such that every graphic degree
vector $B$ of length $t\ge1$ satisfies
\[
 \frac{1}{g(B)}\sum_{1\le p\le q\le t}
       g(B+\e_p+\e_q)
 \le \exp\bigl(c\sqrt{t+e(B)}\bigr).
\]
\end{lemma}

\begin{proof}
Put $m=e(B)$. Given a realization $G$ of $B+\e_p+\e_q$ (allowing
$p=q$), an \emph{edge-abundant alternating witness} is a trail from
$p$ to $q$ of distinct unordered pairs of different vertices, alternating
between edges and non-edges of $G$ and beginning and ending with an edge (so it uses one more edge than non-edge, whence the name).
Such a witness exists: compare $G$ with a realization of $B$ and pair
incidences of the two kinds of edges of their symmetric difference at
each vertex. The two unmatched incidences of edges of $G$ lie at $p,q$
(both at $p$ if $p=q$); following the pairings gives the required trail.
Toggling its pairs produces a realization of $B$.

Choose a shortest witness deterministically for every $(G,p,q)$, and
write it as
\[
       x_0,y_0,x_1,y_1,\ldots,x_{h-1},y_{h-1},
\]
where $x_0=p$ and $y_{h-1}=q$. Let $H$ be the realization of $B$ obtained
by toggling this witness. A shortest witness cannot repeat a vertex at
positions of the same parity: deleting the intervening even segment
would give a shorter alternating witness with distinct pairs.
Consequently the $x_i$ are distinct, as are the $y_j$, although the two
sets $X=\{x_0,\ldots,x_{h-1}\}$ and $Y=\{y_0,\ldots,y_{h-1}\}$ may
intersect.

We bound the number of possible witnesses for a fixed $H$. Consider the
$h\times h$ matrix with entries $\mathbf 1_{\{x_i y_j\in E(H)\}}$,
where a pair of identical vertices is treated as a non-edge.
Except at pairs used in the witness and at pairs of identical vertices,
this matrix agrees with
\[
       \mathbf 1_{\{j<i\}}.
\]
Indeed, if $i<j$ and $x_i y_j$ were an edge of $H$ not used in the
witness, it would also be an edge of $G$, and could replace the segment
from $x_i$ to $y_j$. If $i>j+1$ and $x_i y_j$ were a non-edge of $H$
not used in the witness, it would also be a non-edge of $G$, and could
replace the segment from $y_j$ to $x_i$. Both replacements would give
shorter alternating witnesses. For $i=j$ or $i=j+1$, the pair is
already used in the witness. Each vertex occurs at most twice and is
therefore incident to at most four pairs of the witness. It follows
that each row and each column has at most five exceptional entries
(the fifth allows for a pair of identical vertices). In particular,
\begin{equation}\label{eq:core-triangular}
 \left|\,|N_H(x_i)\cap Y|-i\,\right|\le5,\qquad
 \left|\,|N_H(y_j)\cap X|-(h-1-j)\,\right|\le5 .
\end{equation}
Thus
\[
 d_H(x_i)\ge i-5,\qquad d_H(y_j)\ge h-1-j-5.
\]
Summing the first inequalities and using the distinctness of the
$x_i$ gives
\[
       \frac{h(h-1)}2-5h\le 2m.
\]
In particular, $h\le 2b+11$, where $b=\lceil\sqrt{t+m}\rceil$.

The point is that the possible sets $X,Y$, not just their sizes, can
also be bounded exponentially in $b$. For each vertex $v$ of $H$ put
\[
       w(v)=\min\left\{1,\frac{(d_H(v)+1)^2}{b^2}\right\}.
\]
Since $\min\{1,z^2\}\le z$ for $z\ge0$,
\[
       \sum_v w(v)\le\frac{2m+t}{b}\le2b.
\]
On the other hand, the degree inequalities above imply
\[
 \prod_{v\in X}w(v)
 \ge \prod_{i=0}^{h-1}
       \min\left\{1,\frac{\max\{1,i-4\}^2}{b^2}\right\}
 \ge b^{-10}\left(\frac{b!}{b^b}\right)^2
 \ge \exp(-12b).
\]
For the middle inequality, extending the product to all nontrivial
factors gives the displayed factorial expression. If $h<b+5$, some of these factors are absent; as every factor is at most one, the inequality persists. The last inequality follows from $\log(b!)\ge b\log b-b$ and $\log b\le b$.
The same bound holds for $Y$, by reversing its order. Summing the weights of all subsets of the vertex set gives
\[
 \sum_{S\subseteq V(H)}\prod_{v\in S}w(v)
       =\prod_{v\in V(H)}(1+w(v))
       \le\exp(2b).
\]
Hence there are at most $\exp(14b)$ possible sets of each kind.

Once $X,Y$ are fixed, \eqref{eq:core-triangular} restricts the position
of each vertex in its corresponding order to at most eleven
possibilities. Therefore the number of pairs of orders is at most
$11^{2h}$. As $h\le 2b+11$, the total number of witnesses for a fixed
$H$ is at most
\[
       \exp(28b)\,11^{2(2b+11)}
       =\exp(O(b)).
\]
Given $H$ and the witness, toggling recovers $G$ and its endpoints
recover the perturbation. Summing over $H\in\G(B)$ proves the lemma,
since $b\le2\sqrt{t+m}$.
\end{proof}

The dependence on the square root of the core size has the correct
exponential order: for $B=h_r$, we have $t+e(B)=2r+r^2$ and
\eqref{eq:antiregular-lower} gives an exponential lower bound in $r$.

\subsection{A uniform bound for sparse degree regions}\label{sec:sparse-lemma}

\begin{lemma}\label{th:sparse}
There is an absolute constant $c>0$ such that if $s\ge0$ is an integer,
$n\ge\max\{s,2\}$, and $D$ is graphic with
\[
       \min_i d_i\ge1,\qquad e(D)\le n+s,
\]
then
\begin{equation}\label{eq:sparse-exp}
       \bd^{++}(D)
       \le c\left(n^5+n^4\exp\bigl(c\sqrt{s+1}\bigr)\right).
\end{equation}
\end{lemma}

\begin{proof}
Write $m=e(D)\le2n$. We first consider a fixed pair of endpoints
$p,q$, possibly equal, and realizations $G$ of $D+\e_p+\e_q$ in which
either $p=q$ or $N_G(p)=N_G(q)$. Let $N_{p,q}$ denote the number of
these realizations. We use edge-abundant alternating witnesses as in
the proof of Lemma~\ref{lem:core-exp}.

\medskip\noindent
\emph{Short witnesses.}
If a witness of length $2j+1\le7$ exists, choose one deterministically
and toggle it to obtain a realization $H$ of $D$. For fixed $p,q$,
write the witness as $p=v_0,\ldots,v_{2j+1}=q$. In $H$ its internal
edges are $v_{2i-1}v_{2i}$ for $1\le i\le j$. Their order and
orientations determine the entire witness.
There are at most $(2m)^j$ choices. Thus for the fixed endpoints the
number of such realizations is at most
\[
       g(D)\sum_{j=0}^3(2m)^j=O(n^3)g(D).
\]
Call the remaining realizations \emph{hard} (in this proof only; Section~\ref{sec:three} uses the word with a different meaning).

\medskip\noindent
\emph{A small non-leaf set in hard realizations.}
For a hard realization put
\[
 \begin{split}
 S_0&=\{p,q\},\qquad X=N_G(p)=N_G(q),\\
 Y&=\{y:|X\setminus N_G(y)|\ge2\},\\
 Z&=N_G(Y)\setminus X,\qquad K=X\cup Z,
 \end{split}
\]
where for $p=q$ we simply use $X=N_G(p)$. We use the structural
argument of Jerrum, McKay and Sinclair \cite{JMS92}, in the form given in \cite[proof of Lemma 4.5]{ems}, and recall the details.
Since the original degrees are positive, $|X|\ge2$. The set $X$ is
disjoint from $S_0$, even when the endpoints are distinct: equal
open neighbourhoods rule out the edge $pq$. A missing pair in $X$
would give a witness of length three. Thus $X$ is a clique and $Y$
is disjoint from $X\cup S_0$. An edge $yy'$ within $Y$ would give a
witness $p,x,y,y',x',q$ of length five, by choosing distinct
$x,x'\in X$ with $xy,x'y'$ absent. Hence $Y$ is independent and
$Z$ is disjoint from $Y\cup S_0$.

If a pair $xz$ between $X$ and $Z$ were missing, choose $y\in Y$
adjacent to $z$ and $x'\in X\setminus N_G(y)$ distinct from $x$.
Then $p,x,z,y,x',q$ would be a witness of length five.
Similarly, for a missing pair $zz'$ in $Z$, choose neighbours
$y,y'\in Y$ of $z,z'$, respectively, and distinct $x,x'\in X$ with
$xy,x'y'$ absent. The sequence $p,x,y,z,z',y',x',q$ would give a
witness of length seven. The unordered pairs in these witnesses are
distinct even if $y=y'$ or $p=q$. Thus $K$ is a clique.

Every vertex outside $K$ has a neighbour in $K$: this is immediate
on $S_0$; for vertices in $Y$ it follows from the minimum degree
condition and $N_G(Y)\subseteq K$; and for the remaining vertices it
follows from $|X|\ge2$ and the definition of $Y$. Put $a=|K|\ge2$ and
\[
       b=e(G)-\binom a2-(n-a).
\]
Choosing one edge from each outside vertex to $K$ shows that
\[
       0\le b\le s+1+a-\binom a2,\qquad
       \sum_{v\notin K}(d_G(v)-1)\le2b .
\]
Every vertex of $K$ has degree at least two: if $a\ge3$ this follows
from the clique, and if $a=2$ both vertices are in $X$ and also
adjacent to $p$. Consequently no leaf lies in $K$, all leaves are attached to $K$, and the number of non-leaves is at most
\[
       a+2b\le 2s+2+4a-a^2\le2s+6 .
\]

\medskip\noindent
\emph{Removing unused leaves.}
Choose a shortest witness. It contains at most two internal vertices
of degree one in $G$. Indeed, an internal leaf can occur only once,
because each occurrence uses its unique edge of $G$. Suppose two
leaves occur at positions whose outgoing pair is a non-edge. The
successor of the second leaf differs from the unique neighbour
(the predecessor) of the first leaf, since these vertices occur at
positions of the same parity and a shortest witness has no such
repetition. It also differs from the first leaf. Joining the first
leaf directly to the successor of the second therefore gives a
non-edge, and it is distinct from all retained pairs, since the first
leaf occurs only once. This shortens the witness. Reversing the
witness gives the same conclusion for the other parity, proving the
assertion.

Let $L$ be the set of leaves of $G$. For the fixed endpoints this set
is determined by $D,p,q$, and neither endpoint belongs to it. Let
$T\subseteq L$ be the set of leaves used by the chosen witness.
Remove $U=L\setminus T$ and record their attachment function
$f:U\to V\setminus U$. This is possible because all leaves are
attached to non-leaves. The reduced unperturbed vector is
\[
       B_f=(d_v-|f^{-1}(v)|)_{v\notin U}.
\]
The witness remains intact after deletion, so toggling it proves
that $B_f$ is graphic. Writing $t=|B_f|$, we have
\[
       t\le2s+8,\qquad e(B_f)=m-|U|\le t+s,\qquad
       t+e(B_f)\le5s+16 .
\]
For each fixed $T,f$, deletion injects the corresponding perturbed
realizations into $\G(B_f+\e_p+\e_q)$, with the original retained
labels. Lemma~\ref{lem:core-exp}, also for $p=q$, bounds their number
by
\[
       \exp\bigl(c_1\sqrt{s+1}\bigr)g(B_f)
\]
for an absolute constant $c_1$. For fixed $T$, restoring the recorded
leaf edges extends each realization of $B_f$ uniquely to a
realization of $D$. Distinct attachment functions give disjoint
classes, so $\sum_f g(B_f)\le g(D)$. There are at most
$1+n+\binom n2\le n^2$ choices for $T$. Together with the short
witness estimate, this proves, for every fixed pair of endpoints,
\begin{equation}\label{eq:special-pair}
       N_{p,q}\le Qg(D),\qquad
       Q=c_2 n^3+n^2\exp\bigl(c_1\sqrt{s+1}\bigr),
\end{equation}
where $c_2$ is an absolute constant.

\medskip\noindent
\emph{Reduction of the remaining perturbations.}
Consider distinct endpoints with $N_G(p)\ne N_G(q)$. If $pq$ is
an edge, deleting it gives a realization of $D$ and is injective
for fixed endpoints. Otherwise, after interchanging the endpoint
names if necessary, choose $x\in N_G(q)\setminus N_G(p)$ and
transfer the edge $qx$ to $px$. This yields a realization $G'$ of
$D+2\e_p$. Record the donor $q$ and the vertex $x$, so that the
operation can be reversed. For fixed $p,G'$ there are at most
$n(d_p+2)$ possibilities for these two labels, because
$x\in N_{G'}(p)$. As $N_{p,p}=g(D+2\e_p)$, the total number of
realizations arising in this way, summed over all distinct
perturbation pairs, is at most
\[
       \sum_p n(d_p+2)N_{p,p}
       \le n(2m+2n)Qg(D)\le6n^2Qg(D).
\]
The equal-neighbourhood pairs contribute at most $\binom n2 Qg(D)$,
and the direct edge deletions at most $\binom n2 g(D)$.
Dividing by $g(D)$ proves \eqref{eq:sparse-exp}.
\end{proof}

\subsection{Proof of Theorem~\ref{th:main}}

Fix a positive integer $k$, let $\lambda=(3+\sqrt5)/2$, and for each
sufficiently large integer $n$ set
\[
       r=r(n)=\lceil k\log_\lambda n\rceil,\qquad
       s(n)=r^2+2r-1 .
\]
Choose $N_k$ so that $r\ge2$, $n\ge2r+4$, and $n\ge s(n)$ whenever
$n\ge N_k$. Such a choice is possible since $r=O_k(\log n)$.
Define the explicit simple region
\[
       \mathbb R_k=
       \bigcup_{n\ge N_k}\D\bigl(n,2n+2s(n),n-2,1\bigr).
\]
Proposition~\ref{prop:explicit-two-hub} gives a graphic member
$D_{r(n),n}$ of every such slice (after sorting its coordinates), with
\[
       \bd^{++}(D_{r(n),n})\ge f_{2r-3}
       =\Theta(\lambda^r)=\Theta(n^k).
\]
Here the first $\Theta$ follows from the Fibonacci formula, and the
second from the choice of $r$.

On the other hand, \eqref{eq:sparse-exp} holds for every graphic
member $D$ of the entire slice. Since
$\sqrt{s(n)+1}=\sqrt{r^2+2r}\le r+1$, we obtain
\[
       \bd^{++}(D)
       \le O\bigl(n^5+n^4\exp(c(r+1))\bigr)
       =O(n^{Ck+4})
\]
with an absolute constant $C\ge1$ chosen sufficiently large.
Furthermore, every graphic member has exactly
$n+s(n)=n+O_k((\log n)^2)$ edges and all degrees in $[1,n-2]$.
This proves all assertions of the theorem.

\begin{corollary}\label{cor:refute}
Conjecture~\ref{th:conj} is false, already for simple regions all of whose degrees lie in $[1,n-2]$.
\end{corollary}
\begin{proof}
In particular, for any proposed universal polynomial, a choice of $k$
larger than its degree gives infinitely many exceptions within one
$P$-stable simple region. Taking complements preserves the degree
bounds and $P$-stability and converts the upper and lower estimates
into estimates for the downward perturbation ratio. Explicitly, the complement region is
$$
\overline{\mathbb R}_k=\bigcup_{n\ge N_k}\D\bigl(n,n^2-3n-2s(n),n-2,1\bigr),
$$
again a simple region with all degrees in $[1,n-2]$. Thus
Conjecture~\ref{th:conj} is refuted in its original convention.
The sparsity statement concerns the upward construction; complementation
does not preserve sparsity.
\end{proof}

\section{Prescribed Polynomial Growth and Exact Leading Constant} \label{sec:three}

Theorem~\ref{th:main} constructs sparse regions with arbitrarily large necessary exponents for the upward perturbation ratio. We now refine the refutation by showing that, for every real $\alpha > 2,$ there is a sparse $P$-stable simple region whose downward perturbation ratio is bounded by $n^\alpha$ and whose maximum ratio attains this bound asymptotically, with leading constant one, along an infinite sequence of lengths. All degrees lie between $1$ and $n-2.$
\begin{theorem}[Exact growth without extremal degrees]\label{thm:exact}
For every real number $\alpha>2$ there is a $P$-stable simple region $\R^{\mathrm{exact}}_\alpha$ with degrees $1\le d_i\le n-2$ such that every graphic member satisfies $\bd^{--}(D)\le n^\alpha,$ and there exist graphic members $D_m$ of orders $n_m\to\infty$ such that
\[
  \lim_{m\to\infty}\frac{\bd^{--}(D_m)}{n_m^\alpha}=1.
\]
Consequently, no single polynomial eventually bounds the downward perturbation ratio on all such P-stable simple regions.
\end{theorem}

\subsection{Constructing sparse \texorpdfstring{$P$}{P}-stable simple regions with quadratic upper bounds}

For all non-negative integers $s$ and $n$ define the simple regions
\[
B_s(n)=\mathcal D(n,2n+2s,n-2,1),
\]
and
$$
F_s(n)=\max_{\substack{D\in B_s(n) \\ g(D)>0}}\bd^{--}(D).
$$
If no $D\in B_s(n)$ satisfies $g(D)>0$, this definition leaves $F_s(n)$ undefined.
 For integer $u\ge0$ let
\[
  A(u)=\max \Bigl (\max_B \{\bd^{--}(B): B\text{ graphic},\ |B|+e(B)\le u\} ; 1 \Bigr ).
\]
We will prove that
\begin{theorem}[Uniform quadratic estimate]\label{thm:quadratic}
If $D\in B_s(n)$ is graphic and $n\ge\max\{s,2\}$, then
\begin{equation}\label{eq:exact}
  \bd^{--}(D)\le\left(18+\binom{2s+2}{2} A(5s+8)\right)n^2.
\end{equation}
Therefore for every fixed $s\ge0$ we have $F_s(n)=\Theta_s(n^2)$ as $n\to\infty$; the lower bound, proved in Section~\ref{sec:sharp}, holds for $n\ge s+5$.
\end{theorem}

\subsubsection{Witnesses and short repairs}

Fix distinct labels $p,q$. For any $G\in\mathcal G(D-\e_p-\e_q)$, choose $H\in\mathcal G(D)$. In the symmetric difference, colour $E(H)\setminus E(G)$ red and $E(G)\setminus E(H)$ blue. Pair red and blue incidences at each vertex as far as possible. Exactly two unmatched red incidences remain, one at $p$ and one at $q$. Therefore this procedure already determines the vertices $p$ and $q$.
\begin{observation}\label{th:alt}
For every such pair $G,H$  there is an alternating trail from $p$ to $q$ that starts and ends with a red edge.
\end{observation}
\noindent The argument is the one in the proof of Lemma~\ref{lem:core-exp}, with the roles of the two realizations exchanged; see also \cite[Proposition 2.2]{full}. The red edges are non-edges of $G$, and the blue edges are edges of \(G\). Thus the trail contains one more non-edge than edge. Toggling the pairs along the trail increases the degrees of $p$ and $q$ by one each and preserves all other degrees.

We call an alternating $p$-to-$q$ trail that starts and ends with a non-edge of $G$ a \emph{repair} of $G$, and say that toggling its pairs \emph{repairs} $G$. Equivalently, a repair of $G$ is an edge-abundant alternating witness, in the sense of the proof of Lemma~\ref{lem:core-exp}, in the complement of $G$. In a shortest repair of $G$, each vertex appears at most twice, if it appears twice, its two positions have different parity along the trail.

Call a pair $(G,\{p,q\})$ \emph{short} if $G$ admits a repair from  $p$ to $q$ of length one or three, and \emph{hard} otherwise.

For a fixed $H$, a repair of length one is determined by its single
edge in $H$, so there are at most $e(D)$ possibilities. A repair of
length three is determined by its first and last edges in $H$,
taken in order and with an orientation for each. Their orientations
determine the middle pair, so there are at most $(2e(D))^2$
possibilities. In both cases, toggling the repair in $H$ recovers $G$,
and the endpoints recover $\{p,q\}$.

Summing over $H\in\G(D)$ and dividing by $|\G(D)|$,  we find that the contribution of short pairs to the downward perturbation ratio $\bd^{--}(D)$ is at most
\begin{equation}\label{eq:short}
  e(D)+4e(D)^2\le18n^2,
\end{equation}
where $e(D)=n+s\le2n$.

\subsubsection{A bounded dominating set for hard repairs}
We call $G$ a \emph{hard realization} relative to $\{p,q\}$ if the pair $(G;\{p,q\})$ is hard.
\begin{lemma}\label{lem:dominating}
If $D-\e_p-\e_q$ has a hard realization $G$, then the original non-leaf set $R=\{v:d_v>1\}$, which depends only on $D$, has size $r\le2s+2$. In $G$ every vertex of degree one in $D$ has its unique neighbour in a set $K=K(G)$ of size at most $s+2$.
\end{lemma}

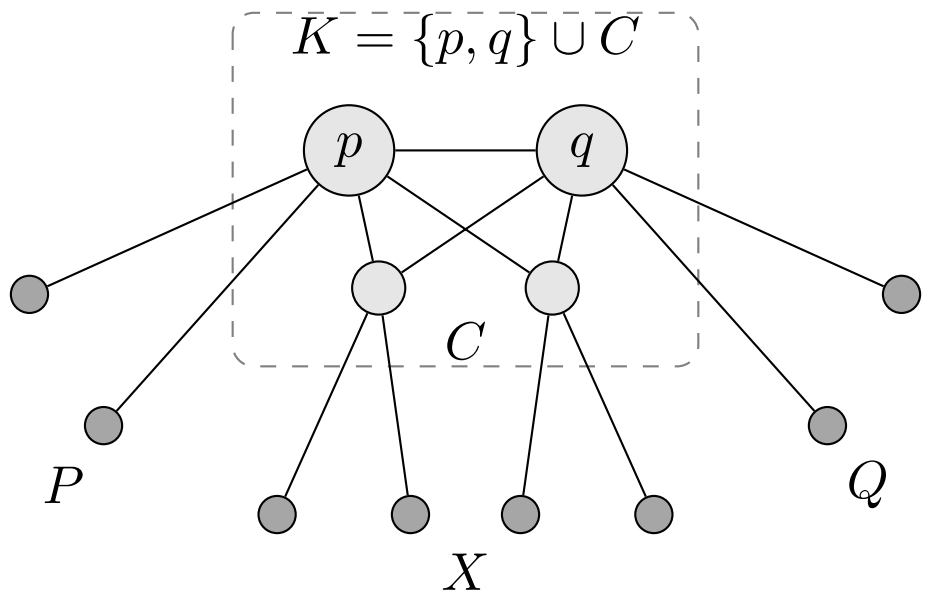
\begin{figure}[htbp]
  \centering
  \begin{tikzpicture}[scale=1.4,
      core/.style={draw,circle,fill=gray!20,inner sep=0pt,minimum size=10pt},
      endpoint/.style={core,minimum size=17pt},
      leaf/.style={draw,circle,fill=gray!70,inner sep=0pt,minimum size=7pt},
      font=\small]
    \node[endpoint] (p) at (-0.55,0) {$p$};
    \node[endpoint] (q) at (0.55,0) {$q$};
    \node[core] (c1) at (-0.41,-0.65) {};
    \node[core] (c2) at (0.41,-0.65) {};
    \node[leaf] (p1) at (-2.06,-0.68) {};
    \node[leaf] (p2) at (-1.71,-1.30) {};
    \node[leaf] (q1) at (2.06,-0.68) {};
    \node[leaf] (q2) at (1.71,-1.30) {};
    \node[leaf] (x1) at (-0.89,-1.72) {};
    \node[leaf] (x2) at (-0.26,-1.72) {};
    \node[leaf] (x3) at (0.26,-1.72) {};
    \node[leaf] (x4) at (0.89,-1.72) {};
    \begin{scope}[on background layer]
      \draw[gray,dashed,rounded corners] (-1.1,0.65) rectangle (1.1,-1.02);
    \end{scope}
    \draw (p)--(q) (p)--(c1) (p)--(c2) (q)--(c1) (q)--(c2);
    \draw (p)--(p1) (p)--(p2) (q)--(q1) (q)--(q2);
    \draw (c1)--(x1) (c1)--(x2) (c2)--(x3) (c2)--(x4);
    \node at (0,0.52) {$K=\{p,q\}\cup C$};
    \node at (0,-0.9) {$C$};
    \node at (-1.9,-1.58) {$P$};
    \node at (1.9,-1.58) {$Q$};
    \node at (0,-1.99) {$X$};
  \end{tikzpicture}
  \caption{Mandatory incidences in a hard realization. Extra edges are allowed where compatible     with the absence of a length-three repair and the edge budget.}\label{fig:dominating}
\end{figure}

\begin{proof}
In a hard realization $G$ the edge $pq$ is present, else a length-one repair exists. Both endpoints therefore have original degree at least two. Partition the remaining vertices into $P,Q,C,X$ according to adjacency only to $p$, only to $q$, to both, or to neither, respectively. If distinct $x\in Q\cup X$ and $y\in P\cup X$ were adjacent, then $(p,x,y,q)$ would be a length-three repair. Consequently every vertex of $X$ has neighbours only in $C$. Its degree is positive because it is not an endpoint. Set $K=\{p,q\}\cup C$ (see Figure~\ref{fig:dominating}). The set $K$ dominates $G$, and $e(G[K])\ge1+2|C|$. Hence
\[
  n+s-1=e(G)\ge1+2|C|+n-(2+|C|)=n-1+|C|.
\]
In particular $|C|\le s$. Let $b=e(G)-e(G[K])-(n-|K|)$ be the excess over the forced edges.
Then $0\le b\le s-|C|$. Because each outside vertex has at least one edge to $K$,
\[
  \sum_{v\notin K}(d_G(v)-1)\le2b.
\]
Each vertex of $K$ has original degree at least two. All other degrees equal their original values.
It follows that
\[
  r\le |K|+2b\le 2+|C|+2(s-|C|)\le2s+2.
\]
Every original leaf lies outside $K$ and is adjacent to it, proving the last assertion.
\end{proof}

\subsubsection{Two-leaf compression}

\begin{lemma}\label{lem:compression}
A shortest alternating repair in a hard realization uses at most two internal
vertices of original degree one.
\end{lemma}

\begin{proof}
Write the repair $p=v_0,\ldots,v_{2m+1}=q$. Recall that no vertex can recur at positions
of the same parity. A vertex of original degree one differs from the endpoints and occurs at most once.

Suppose two such leaves occur at even internal positions $2i<2j$. The first leaf's unique
neighbour is $v_{2i-1}$, since the incoming pair is an edge of $G$. The vertex $v_{2j+1}$ is distinct from $v_{2i-1}$ by the parity property and distinct from $v_{2i}$ by the leaf's single occurrence. Therefore $v_{2i}v_{2j+1}$ is a non-edge. Replacing the intermediate segment by that pair preserves alternation and pair distinctness: no other retained non-edge can use that leaf. This shortens the repair, a contradiction. Reversal yields the corresponding assertion for odd internal positions. Thus at most two original leaves are used.
\end{proof}

For fixed endpoints and a hard realization choose a shortest repair. Let $L=\{v\in V:d_v=1\}$ be the set of original degree-one vertices in $D$. Neither endpoint belongs to $L$, by Lemma~\ref{lem:dominating}, and every vertex of $L$ has degree one in $G$. Let $T\subseteq L$ be the vertices of $L$ used by the repair.

Remove $U=L\setminus T$ and record their attachment function $f:U\to V\setminus U$. We can do this because Lemma~\ref{lem:dominating} ensures that no removed leaf is adjacent to another removed leaf. Define $m_f(v)=|f^{-1}(v)|$ and the reduced degree sequence $B_f=(d_v-m_f(v))_{v\notin U}$. The sequence $B_f$ is graphic because the retained alternating repair can be toggled in the reduced realization, increasing the degrees of $p$ and $q$ by one and preserving all other degrees. If $r'=n-|U|$, then
\[
  r'\le2s+4,\qquad e(B_f)=n+s-|U|=r'+s,\qquad |B_f|+e(B_f)\le5s+8.
\]
For each fixed $T,f$, deletion injects the corresponding hard realizations into $\mathcal G(B_f-\e_p-\e_q)$.
Their count is at most $A(5s+8)g(B_f)$. Restoring all recorded leaf edges is a bijection from $\mathcal G(B_f)$ onto the class of the original realizations. For fixed $T$, distinct $f$ give disjoint classes, so
\begin{equation}\label{eq:disjoint}
  \sum_f g(B_f)\le g(D).
\end{equation}
This is the essential multiplicity control; the number of attachment functions need not be
polynomial. There are at most $1+n+\binom n2\le n^2$ possible $T$. Finally every hard pair has both
endpoints in the fixed set $R$, of size at most $2s+2$. Thus the total hard contribution is at most
$\binom{2s+2}{2}n^2 A(5s+8)$, which together with \eqref{eq:short} proves the upper bound in Theorem~\ref{thm:quadratic}. \qed

\subsubsection{Sharpness of the Quadratic Estimate}\label{sec:sharp}

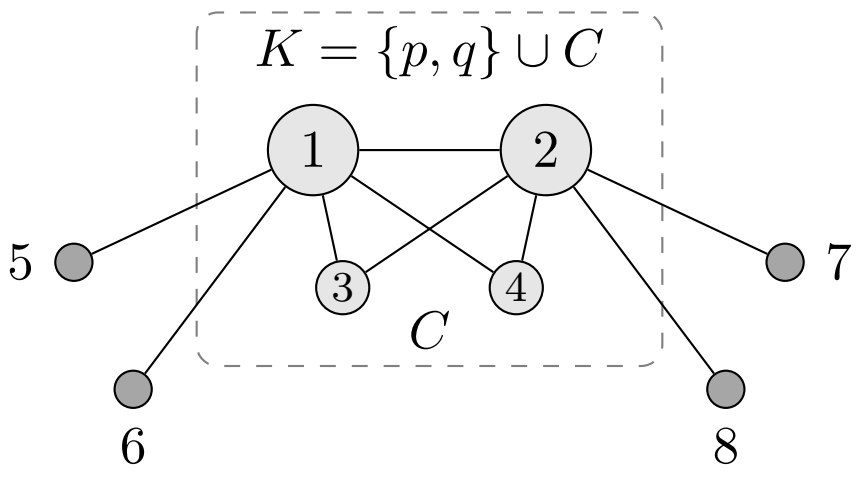
\begin{figure}[htbp]
  \centering
  \begin{tikzpicture}[scale=1.4,
    core/.style={draw,circle,fill=gray!20,inner sep=0pt,minimum size=10pt},
    endpoint/.style={core,minimum size=17pt},
    leaf/.style={draw,circle,fill=gray!70,inner sep=0pt,minimum size=7pt},
    font=\small
  ]
    \node[endpoint] (p) at (-0.55,0) {$1$};
    \node[endpoint] (q) at ( 0.55,0) {$2$};
    \node[core,font=\scriptsize] (c1) at (-0.41,-0.65) {$3$};
    \node[core,font=\scriptsize] (c2) at ( 0.41,-0.65) {$4$};
    \node[leaf,label=left:$5$]  (p1) at (-1.68,-0.53) {};
    \node[leaf,label=below:$6$] (p2) at (-1.40,-1.13) {};
    \node[leaf,label=right:$7$] (q1) at ( 1.68,-0.53) {};
    \node[leaf,label=below:$8$] (q2) at ( 1.40,-1.13) {};

    \begin{scope}[on background layer]
      \draw[gray,dashed,rounded corners] (-1.10,0.65) rectangle (1.10,-1.02);
    \end{scope}
    \draw (p)--(q) (p)--(c1) (p)--(c2) (q)--(c1) (q)--(c2);
    \draw (p)--(p1) (p)--(p2) (q)--(q1) (q)--(q2);
    \node at (0,0.46) {$K=\{p,q\}\cup C$};
    \node at (0,-0.85) {$C$};
  \end{tikzpicture}
  \caption{The two-hub realization, where $D=(t+1+a,t+1+b,2_t,1_{\ell})$
    for $t=2$ and $a=b=2$. The endpoints $p$ and $q$ are vertices $1$ and
    $2$, and their common neighbors form $C=\{3,4\}$.}
  \label{fig:3}
\end{figure}

Fix $s\ge 0$, put $t=s+1$, and take $\ell=n-t-2 \ge 2$, $a=\lfloor \ell/2\rfloor$, $b=\ell-a$. Consider the \textbf{two-hub degree sequence}
\[
  D=(t+1+a,t+1+b,2_t,1_{\ell}).
\]
Its realizations are easy to count; see Figure \ref{fig:3}.

It belongs to the region: its edge count is $n+s$ and its degrees are between $1$ and $n-2$. The two hub degrees sum to $2t+2+\ell$, the largest possible value, since the hub edge contributes at most two to this sum, each core vertex at most two, and each leaf at most one. Hence all core vertices attach to both hubs, the hubs are joined, and $g(D)=\binom {\ell}{a}$. In the downward perturbation of both hubs, choose two leaves to form a separate edge, attach the remaining leaves with multiplicities $a-1,b-1$, and retain all other edges. These give distinct realizations and hence
\[
  \bd^{--}(D)\ge\frac{\binom{\ell}{2}\binom{\ell-2}{a-1}}{\binom {\ell}{a}}
  =\frac{ab}{2}=\left(\frac18+o(1)\right)n^2.
\]
This proves non-emptiness of the region for sufficiently large $n$ and the lower bound in Theorem~\ref{thm:quadratic}. \qed

\subsection{A leaf-extension inequality}
We now describe a leaf-extension operation that increases the order by one, preserves the region parameter $s$, and controls the possible decrease in the downward perturbation ratio. If the original sequence belongs to $B_s(n)$ then the extended one belongs to $B_s(n+1).$
\begin{proposition}\label{prop:leaf}
Suppose a graphic degree sequence $D$ has $\ell\ge2$ leaves and $r=n-\ell$ other vertices,
and choose a label $h$ with degree $d_h\ge3$ and $d_h-r+2>0$. Put $D'=(D+\e_h,1)$. Then
\[
  \bd^{--}(D')\ge\frac{\ell-1}{\ell+1}\frac{d_h-r+2}{d_h+1}\,\bd^{--}(D).
\]
If $D\in B_s(n)$, then, after sorting, $D'\in B_s(n+1)$.
\end{proposition}

\begin{proof}
The extension adds one edge and one vertex, so the region parameter $s$ is unchanged. The
old bound $d_h\le n-2$ becomes $d'_h\le n-1=(n+1)-2$, and all degrees are positive. For a
uniformly chosen realization of $D'$, let $a_h$ count its leaf neighbours of $v_h$. The $\ell +1$ leaf labels are exchangeable, and deleting the new leaf when it is attached to $v_h$ gives exactly the realizations of $D$. Therefore
\[
  \frac{g(D')}{g(D)}=\frac{\ell+1}{\mathbb E[a_h]}\le\frac{\ell +1}{d_h-r+2}.
\]
The inequality follows because $h$ has at most $r-1$ non-leaf neighbours. For any old pair $i<j$ for which $E=D-\e_i-\e_j$ is graphic, the extended vector $E'=(E+\e_h,1)$ is graphic. The vertex $h$ remains a non-leaf, since $d_h\ge3$. At least $\ell-2$ old leaf labels remain degree one, so $E'$ has at least $\ell-1$ leaves. Applying the same identity, now using that the hub degree in $E'$ is at most
$d_h+1$, gives
\[
  \frac{g(E')}{g(E)}\ge\frac{\ell -1}{d_h+1}.
\]
Divide by the base ratio and sum over all old pairs. The new pairs are nonnegative contributions, establishing the result.
\end{proof}

\begin{proposition}[Near-monotonicity above the quadratic scale]\label{prop:near}
Suppose $n\ge16(s+2)^2$ and $F_s(n)>18n^2$. Then
\[
  F_s(n+1)\ge\left(1-\frac{6(s+2)^2}{n}\right)F_s(n).
\]
\end{proposition}

\begin{proof}
A maximizing choice has a hard realization by \eqref{eq:short}. Lemma~\ref{lem:dominating} gives $r\le 2s+2$ and a set $K$ of size at most $s+2$ containing the neighbours of all $\ell = n-r$ leaves. Thus some $v\in K$ has at least $\ell/(s+2)$ leaf neighbours in $G$; as $d_v\ge d_G(v)$, we get
$d_v\ge \ell/(s+2)\ge n/[2(s+2)]$. The hypotheses of Proposition~\ref{prop:leaf} hold. Its factors can be written as $1-2/(\ell +1)$ and $1-(r-1)/(d_v+1)$. Since $\ell \ge n/2$, the losses are at most $4/n$ and $4(s+2)^2/n$, respectively. Their sum is bounded by $6(s+2)^2/n$. The extended sequence lies in the next region, proving the estimate.
\end{proof}

\subsection{Exponential seeds and the first crossing}

\subsubsection{A half-graph seed and forced padding}

For $m\ge2$, let $\bar H_m$ be the degree vector of the complement of the anti-regular graph in Definition~\ref{def:anti}. The graph $H_m$ has $m^2$ edges and a unique labelled realization. By \eqref{eq:antiregular-lower} and the complementation identity following \eqref{eq:bound2},
\[
  |V(\bar H_m)|=2m,\qquad e(\bar H_m)=m^2-m,\qquad \bd^{--}(\bar h_m) \ge 2^{m-2}.
\]
The complement itself may have extreme degrees. To obtain a sparse seed in the downward convention, we apply the two-hub padding of Section~\ref{sec:padding} to this complement. For
any graphic core $H$ of length $t$, and even $\ell\ge2$, put
\[
  D(H,\ell)=\bigl((t+1+\ell/2)_2,H+2\mathbf 1,1_\ell\bigr).
\]
Here $H + 2\mathbf 1$ denotes componentwise addition of two. Consider the following realization: Connect the two hubs to one another and to all core vertices, and distribute the leaves equally between them. The degree sum of the two hubs is $2t+2+\ell$, its maximum possible value since each designated leaf has degree one. Equality forces all the specified hub-core incidences, and forces each leaf to be adjacent to exactly one hub. Consequently
\begin{align*}
  g(D(H,\ell))&=\binom{\ell}{\ell/2}g(H),\\
  g(D(H,\ell)-\e_i-\e_j)&=\binom{\ell}{\ell/2}g(H-\e_i-\e_j)
\end{align*}
for every pair of original core labels $i,j$ (also when the core perturbation is invalid: then some core vertex has degree one in $D(H,\ell)-\e_i-\e_j$, the hub degree sum exceeds the largest possible value, which is at most $2t+1+\ell$, and both sides vanish). Thus
$\bd^{--}(D(H,\ell))\ge\bd^{--}(H)$. The padded vector has order $n=t+2+\ell$, edge count $n+s$ for $s=e(H)+t-1$, and all its degrees are in $[1,n-2]$. After sorting, it is a member of $B_s(n)$.

\subsubsection{A first-crossing argument}

Fix $\alpha>2$. Let $s_m=m^2+m-1$, $\ell_m=2(s_m+2)^4$, and $N_m=2m+2+\ell_m$. The padded seed $D(\bar h_m,\ell_m)$ is in $B_{s_m}(N_m)$ and has downward perturbation ratio at least $2^{m-2}$. Since $N_m$ is polynomial in $m$, for sufficiently large $m$,
\[
  F_{s_m}(N_m)>N_m^\alpha.
\]
The construction in Section \ref{sec:sharp} ensures that all subsequent slices contain graphic members. For fixed $s_m$,
Theorem~\ref{thm:quadratic} shows $F_{s_m}(n)/n^\alpha\to0$. Define the finite first crossing
\[
  n_m=\min\{n\ge N_m:F_{s_m}(n)\le n^\alpha\}.
\]
For large $m$, $n_m>N_m$ and $F_{s_m}(n_m-1)>(n_m-1)^\alpha>18(n_m-1)^2$. Since $n_m-1\ge N_m\ge2(s_m+2)^4\ge16(s_m+2)^2$, Proposition~\ref{prop:near} applies at $n=n_m-1$ and yields
\[
  1\ge\frac{F_{s_m}(n_m)}{n_m^\alpha}
  \ge \left(1-\frac{6(s_m+2)^2}{n_m-1}\right)\left(1-\frac{1}{n_m}\right)^\alpha.
\]
The right-hand side tends to one because $n_m\ge N_m\ge2(s_m+2)^4$. Form the simple
region
\[
  \R^{\mathrm{exact}}_\alpha=\bigcup_{m\ge m_0(\alpha)} B_{s_m}(n_m).
\]
This region has members only at the lengths $n_m$, which suffices for $P$-stability and for the conjecture. All sequences in every region obey the two extreme-degree restrictions. All graphic members satisfy the prescribed bound by definition of the maximum at the crossing. Thus $n^{\lceil\alpha\rceil}$ is a polynomial stability bound.  in the downward convention; by the comparison in the Appendix of \cite{ems}, the upward ratio is then bounded by a polynomial of order $n^{\lceil\alpha\rceil+6}.$ Graphic maximizers exist in each finite nonempty region and satisfy the claimed limit; their orders tend to infinity. For any polynomial $q$, choosing $\alpha>\max\{2,\text{degree of } q\}$ produces infinitely many exceptions to $q$ in a single $P$-stable region. This proves Theorem~\ref{thm:exact}. \qed

\section{The limitations of controlling perturbation ratios}\label{sec:four}
From now on we will study the relationship between large perturbation ratios and the proximity of non-graphic degree sequences. Although sufficiently large perturbation ratios can be localized near non-graphic sequences under suitable sparsity assumptions, we show that even a growing distance from all non-graphic sequences of even degree sum does not guarantee a polynomial bound. In particular, we construct graphic degree sequences whose distance from the non-graphic set tends to infinity, whilst their downward perturbation ratios grow faster than every polynomial. This phenomenon persists even within regions having \emph{polylogarithmic excess}.

The constructions in Sections~\ref{sec:two} and \ref{sec:three} show that a simple region can contain $P$-stable sequence families without a universal polynomial bound, common to all families. We now ask how the presence of non-graphic sequences within a region is related to large perturbation ratios of its graphic members.

We begin with regions in which all degrees are positive, no vertex can have full degree, and the number of edges is prescribed. First we identify exactly when such a region contains non-graphic sequences and describe how those sequences are distributed. We then use the Erd\H{o}s--Gallai inequalities and alternating repairs to relate a large downward perturbation ratio to the distance from a non-graphic sequence. Finally, we examine whether this relation can be reversed: can a graphic sequence remain far from every non-graphic sequence while still having a large perturbation ratio?

\bigskip\noindent
For the remainder of the paper, let $S\ge0$ be even and put
$$
 \R_S(n)=\D(n,2n+S,n-2,1),\qquad
 \B_S(n)=\{D\in\R_S(n):g(D)=0\}.
$$
The parameter $S$ measures the \textbf{excess} of the degree sum over $2n$. The slices $B_s(n)$ in Section~\ref{sec:three} coincide with $\R_{2s}(n)$. We also consider the set of length-$n$ non-graphic degree sequences:
$$
 \N_n=\{B\in\mathbb Z^n:n-1\ge b_1\ge\cdots\ge b_n\ge0;\ \sum B \text{ even; }\ g(B)=0\}.
$$

For a vector $D$ and a set $\mathcal A$ of sorted vectors of the same length, let $D^\downarrow$ denote the non-increasingly reordered (or \textbf{sorted}) vector obtained from $D$. Define
$$
 \|D,\A\|_1=\min_{B \in \A} \|D^\downarrow-B\|_1,
 \qquad \rho(D)=\|D,\N_n\|_1,
$$
with distance to the empty set interpreted as infinity. Sorting minimizes the $\ell_1$-distance over all re-labellings. In a fixed-sum region, half of this distance is the minimum number of unit transfers needed to transform $D$ into a sequence in $\A$. When the degree sums differ, the distance also allows changes in the total sum. The restriction to even sums removes the trivial obstruction from odd degree sums. Throughout, distance refers to degree vectors.

For $1\le k\le n$, define the \textbf{Erd\H{o}s--Gallai slack} by
\begin{equation}\label{eq:eg}
 s_k(D)=k(k-1)+\sum_{i>k}\min(k,d_i)-\sum_{i\le k}d_i,
\end{equation}
where the coordinates have first been sorted. By the Erd\H{o}s--Gallai theorem \cite{eg}, an even-sum degree sequence is graphic if and only if $s_k(D)\ge0$ for every $k$. We shall use two elementary properties of this slack.

\begin{lemma}\label{lem:slackdist}
For degree vectors $D$ and $B$ of length $n$ with entries in $[0,n-1]$,
$$
 |s_k(D)-s_k(B)|\le\|D^\downarrow-B^\downarrow\|_1.
$$
In particular, if $D$ is graphic and $s_k(D)\ge c$ for all $k$, where $c$ is a nonnegative integer, then $\rho(D)\ge c+1$.
\end{lemma}
\begin{proof}
The first inequality follows by applying the triangle inequality and the $1$-Lipschitz property of $x\mapsto\min(k,x)$ to \eqref{eq:eg}. Every $B\in\N_n$ has $s_k(B)\le-1$ at some index $k$, so its distance from $D$ is at least $c+1$. For related results on Erd\H{o}s--Gallai differences, see Barrus \cite{barrus}.
\end{proof}

\noindent
For a vertex-labelled vector and a nonempty set $H$ of $k$ labels, put
$$
 s_H(D)=k(k-1)+\sum_{v\notin H}\min(k,d_v)-\sum_{v\in H}d_v.
$$
Then $s_k(D)=\min_{|H|=k}s_H(D)$, since the sum of $d_v+\min(k,d_v)$ over $H$ is maximized by taking the $k$ largest degrees.

\subsection{Non-graphic sequences in degree regions}
\begin{proposition}\label{prop:threshold}
Let $n\ge6$, assume that $D=(n-1>d_1\ge \ldots \ge d_n>0)$ and $\Sigma D=2n+S$ where $S$ is even. If $S>n(n-5)$ then $D$ is graphic.
\end{proposition}
\begin{proof}
By simple enumeration $\Sigma\le n(n-2).$ Consider the complementary degree sequence $\bar D$. Here $\Sigma \bar D<2n$, so at most $n-1$ edges can be in a complemented graph. Since $n-1>d_1$ therefore we have $\bar d_i\ge 1.$ And this is the degree sequence of a forest. So, by  a second complementation, the original degree sequence is also graphic.
\end{proof}

\medskip\noindent
Next we derive bounds on the parameters of non-graphic sequences and on their proportion within the region.

For $D\in\R_S(n)$, let $K=|\{i:d_i>1\}|$ be the number of entries
greater than one. For each Erd\H{o}s--Gallai index $1\le k\le n$, define
\[
 T_k=\sum_{i>k}(d_i-1),\qquad
 E_k=\sum_{i>k}\min(k-1,d_i-1).
\]
Thus $T_k$ is the excess above degree one in the tail after index $k$,
and $E_k$ is its truncated version. Since the degree sum is $2n+S$,
\[
 \sum_{i>k}d_i=n-k+T_k,\qquad
 \sum_{i\le k}d_i=n+k+S-T_k.
\]
Substituting these identities and
$\min(k,d_i)=1+\min(k-1,d_i-1)$ into identity \eqref{eq:eg} gives
\begin{equation}\label{eq:slack}
 s_k(D)=k^2-3k-S+T_k+E_k.
\end{equation}

\begin{proposition}\label{prop:counts}
If $D\in\B_S(n)$, then $K\le S/2+2$. Every index $k$ for which
$s_k(D)<0$ satisfies
\[
 2\le k<\frac{3+\sqrt{9+4S}}{2},\qquad T_k\le S+1.
\]
The bound $K\le S/2+2$ is sharp for $n\ge S/2+6$. Moreover, for
$S=O((\log n)^2)$,
\[
 \frac{|\B_S(n)|}{|\R_S(n)|}
 \le \exp\bigl(-a\sqrt n+O((\log n)^2)\bigr)
\]
for an absolute constant $a>0$.
\end{proposition}

\begin{proof}
Fix an index $k$ with $s_k(D)<0$. Then $k\ge2$, since
$s_1(D)=n-1-d_1\ge1$. Because $D$ is sorted, the tail after index $k$
contains exactly $\max\{K-k,0\}$ entries greater than one. Each such
entry contributes at least two to $T_k+E_k$, so
\[
 T_k+E_k\ge 2\max\{K-k,0\}\ge 2(K-k).
\]
Together with $s_k(D)<0$, identity \eqref{eq:slack} gives
\[
 2K<S+5k-k^2\le S+6.
\]
Since $S$ is even and $K$ is an integer, it follows that $K\le S/2+2$.

Nonnegativity of $T_k+E_k$ gives $k^2-3k-S<0$, which yields the
upper bound on $k$. Also, $k^2-3k\ge-2$ for every integer $k\ge2$,
so \eqref{eq:slack} gives $T_k\le S+1$. The sequence
$(n-2,S/2+4,2^{S/2},1^{n-2-S/2})$ belongs to $\R_S(n)$ when
$n\ge S/2+6$. It has $K=S/2+2$ and $s_2=-2$, proving sharpness
of the bound on $K$.

For a non-graphic sequence, choose a violating index. There are
$O(1+\sqrt S)$ possible indices and at most $n^k$ choices for the
leading $k$ entries. Subtracting one from each tail entry gives a
partition of an integer at most $S+1$, padded with zeros. The number
of such partitions is at most $2^{S+2}$, by comparison with
compositions. Thus
\[
 |\B_S(n)|\le \exp\bigl(O((1+\sqrt S)\log n+S+1)\bigr).
\]

For a lower bound on $|\R_S(n)|$, let $L_0=\lfloor\sqrt n/2\rfloor$.
For each subset of $\{2,\ldots,L_0\}$, form a partition of $n+S$
using the selected parts, the distinguished part $L_0+S+1$, and
enough parts equal to one to complete the sum. When
$S=O((\log n)^2)$ and $n$ is sufficiently large, this is possible,
the partition has at most $n$ parts, and its largest part is at
most $n-3$. Pad with zeros to length $n$ and add one to each entry.
These are distinct members of $\R_S(n)$ because the selected subset
can be recovered from the parts between $2$ and $L_0$ before adding
one. Consequently $|\R_S(n)|\ge2^{L_0-1}$. Combining the estimates
proves the assertion. For related predominance results see \cite{full}.
\end{proof}

\subsection{An edge-repair bound for large perturbation ratios}\label{sec:repair}
\begin{theorem}\label{thm:repair}
Let $D\in\R_S(n)$ be graphic and $M=2n+S$. If $\bd^{--}(D)>M/2+(3S+5)M^2$, then for some $k\ge2$, we have
\begin{equation}
\begin{split}
0\le s_k(D)&\le2S-2(k-2)(k-1)-2,\\
T_k+E_k&\le3[S-(k-2)(k-1)].
\end{split}\label{eq:local}
\end{equation}
If also $n\ge S+6$, then $\|D,\B_S(n)\|_1\le4S-2$.
\end{theorem}
\begin{proof}
Let $F$ be any labelled realization of $D-\e_i-\e_j$, with $i<j$. We consider three operations that turn $F$ into a realization of $D$.

\medskip\noindent
\emph{Repairs using one or three edge changes.} We first consider the usual one-edge and three-edge repairs and bound the number of possible pre-images. If $ij$ is absent, insert it. Otherwise partition the vertices other than $i,j$ into $P,Q,R,T$, according as they are adjacent to $i$ only, to $j$ only, to both, or to neither. (Here we use the original notations of Jerrum, McKay and Sinclair.) A second possible repair deletes an edge $xy$ with $x\in Q\cup T$ and $y\in P\cup T$ and inserts $ix,jy$. The endpoints $x,y$ must be distinct. If this repair is impossible, $T$ is independent, its neighbours all belong to $R$, and no edge joins $Q\cup T$ to $P\cup T$.

Since all vertices in $T$ have positive degree in $F$, select one incident edge for each of them. Together with the edges incident to $i$ or $j$, the selected edges number
$$
 1+|P|+|Q|+2|R|+|T|=n-1+|R|.
$$
Call them the selected edges; call the remaining edges extra edges. The graph $F$ has $n+S/2-1$ edges, so the number of extra edges is $S/2-|R|$. All vertices outside $\{i,j\}\cup R$ that have degree greater than one must be incident to an extra edge. Therefore
\begin{equation}\label{eq:Krepair}
 K\le2+|R|+2(S/2-|R|)=S+2-|R|.
\end{equation}

\medskip\noindent
\emph{Repair using five edge changes.} Suppose there is no three edge repair. Then suppose distinct nonadjacent vertices $r_1,r_2\in R$ have leaf neighbours $x,y\in T$, respectively. Delete $r_1x,r_2y$ and insert $ix,jy,r_1r_2$. This increases precisely the degrees of $i,j$ by one. The resulting graph has no edge joining two leaves: before the repair each leaf outside $\{i,j\}$ is adjacent to a vertex in $\{i,j\}\cup R$, which has degree at least two in $D$, and the changed leaf edges have the same property. Hence there are $n-K$ edges incident to leaves and $K+S/2$ edges between vertices of degree at least two.

To recover a pre-image of a given realization of $D$, the first repair requires the choice of one edge ($M/2$ possibilities); the second requires two directed edges ($M^2$ possibilities); and the third requires two directed edges and a directed edge between vertices of degree at least two. The last number is at most
$$
 M^2(2K+S)\le(3S+4)M^2
$$
by \eqref{eq:Krepair}. The endpoints of the chosen directed edges identify the deficits, and the repair type and chosen edges determine the original graph. For each repairable deficit realization, choose one applicable repair and one choice of its edges. Counting pre-images gives at most $g(D)[M/2+(3S+5)M^2]$ repairable deficit realizations in total, including the choice of deficit pair. By hypothesis, there exists a deficit realization to which none of the three repairs applies. We now examine such a realization.

\medskip\noindent
\emph{A set with small slack.} Fix such an $F$ and put
$$
 H=\{i,j\}\cup\{r\in R:r\text{ has a leaf neighbour in }T\},\qquad k=|H|.
$$
The failure of all three repairs implies that $H$ is a clique. Writing $e_F(H,H^c)$ for the number of edges between $H$ and its complement, we have
$$
 \sum_{v\in H}d_v=k(k-1)+e_F(H,H^c)+2
 \quad\text{and}\quad \sum_{v\notin H}d_v=e_F(H,H^c)+2|E(F-H)|.
$$
Using $\min(k,d_v)\le d_v$ in the definition of $s_H(D)$ gives $s_H(D)\le2|E(F-H)|-2$.

At least $\binom{k-2}{2}$ extra edges lie inside $H\cap R$. An edge of $F-H$ is either extra or is a selected edge from a vertex of $T$ to $R$. In the latter case its vertex in $T$ cannot be a leaf, since every leaf in $T$ has its neighbour in $H$. Each such vertex has a further incident extra edge, and these extra edges are distinct because $T$ is independent. It follows that
$$
 |E(F-H)|\le2\left(S/2-|R|-\binom{k-2}{2}\right).
$$
Since $|R|\ge k-2$ and $s_k(D)\le s_H(D)$, we obtain
$$
 0\le s_k(D)\le s_H(D)\le 2S-2(k-2)(k-1)-2.
$$
The bound on $T_k+E_k$ follows from identity \eqref{eq:slack}.

\medskip\noindent
\emph{Distance to a non-graphic sequence.} Suppose $n\ge S+6$. Starting with the labelled vector $D$, transfer units from coordinates outside $H$ that exceed one to coordinates in $H$ that are less than $n-2$. There is enough capacity in $H$ to reduce all outside degrees to one because $k(n-3)\ge n+S$. Each transfer decreases $s_H$ by at least one. If all outside degrees reach one, then $s_H=k^2-3k-S<0$, using $(k-2)(k-1)\le S-1$ from the preceding slack bound. Thus a non-graphic vector of the same degree sum and degree bounds is obtained after at most $2S-1$ transfers (stop at the first negative slack). Sorting cannot increase the distance, so $\|D,\B_S(n)\|_1\le4S-2$.
\end{proof}

\begin{corollary}\label{cor:sparse-local}
Let $D_n\in\R_{S_n}(n)$ be graphic for an unbounded set of lengths, with $S_n=O((\log n)^2)$. If $\bd^{--}(D_n)\ge n^\alpha$ for some fixed $\alpha>2$, then for all sufficiently large such $n$,
$$
 \rho(D_n)\le\|D_n,\B_{S_n}(n)\|_1=O((\log n)^2),
$$
and there is an index $k=O(\log n)$ with $s_k(D_n)=O((\log n)^2)$.
\end{corollary}
\begin{proof}
The repair threshold is $O(n^2(1+S_n))=o(n^\alpha)$ and $n\ge S_n+6$ eventually. Theorem~\ref{thm:repair} gives both conclusions, since $(k-2)(k-1)\le S_n-1$ and $\B_{S_n}(n)\subseteq\N_n$.
\end{proof}

\section{Large perturbation ratios far from non-graphic sequences}\label{sec:five}
We now ask whether a sufficiently large distance from all members of $\N_n$ suffices to bound the perturbation ratio by one fixed polynomial. The following theorem gives a negative answer. Its proof modifies the anti-regular graph of Definition~\ref{def:anti}: deleting the edges of a small clique creates positive slack, attaching leaves allows control of the length and excess, and a sequence of degree-decreasing perturbations creates many additional realizations. Recall that $\rho(D)=\|D,\N_n\|_1$.

\begin{theorem}[Fixed and growing distance from non-graphic sequences]\label{thm:strong}
For all positive integers $C,p$, there are graphic $D\in\R_S(n)$ of arbitrarily large length such that
\begin{equation}
\rho(D)>C,\qquad \bd^{--}(D)>n^p.\label{eq:strong}
\end{equation}
One may additionally require $S=O_{C,p}((\log n)^2)$. In particular $\|D,\B_S(n)\|_1>C$ as well.

Moreover, writing $h=\lfloor\log_2 n\rfloor$, the following stronger statements hold for every sufficiently large integer $n$ (the degree vector and excess may depend on $n$):
\begin{enumerate}
\item Without a sparsity restriction, there is a graphic $D\in\R_S(n)$ with
$$
\rho(D)>\tfrac12\sqrt h,
\qquad \log_2\bd^{--}(D)\ge\tfrac1{12}\sqrt n.
$$
\item For each fixed $\delta>0$, there is a graphic $D\in\R_S(n)$ with $S=O_\delta(h^{2+2\delta})$ and
$$
\rho(D)>\tfrac12\sqrt{\delta\log_2 h},
\qquad \log_2\bd^{--}(D)\ge\tfrac14 h^{1+\delta/2}.
$$
\end{enumerate}
Both families have superpolynomial perturbation ratios. The second statement permits any fixed exponent strictly greater than two in the excess bound, but does not assert divergent distance with $S=O((\log n)^2)$.
\end{theorem}
\begin{proof}
Let $c,T$ be positive integers, let $A=c(c+1)$, and choose integers $m,\ell$ with $\ell\ge0$ and
\begin{equation}\label{eq:msize}
 m>\max(T,c+1)+c+T+2.
\end{equation}
We start with the anti-regular graph $H_m$ from Definition~\ref{def:anti}. Delete all edges within $\{u_1,\ldots,u_{c+1}\}$, and attach $\ell$ new labelled leaves to $u_1$. Call the resulting vector $D_0$ of length $n=2m+\ell$. For $0\le j\le T$, put
$$
D_j=D_0-\sum_{i=1}^j(\e_{u_i}+\e_{v_{m-T+i}}).
$$
These vectors are graphic: for each of the $j$ distinct pairs of indices $i,z=m-T+i$, delete $u_iv_i,u_zv_z$ and add $u_zv_i$. All degrees are between $1$ and $n-1-c\le n-2$. The total degree sum is $2m^2-A+2\ell-2j$, so the excess is
\begin{equation}\label{eq:excess}
 S=2m^2-4m-A-2j.
\end{equation}

\medskip\noindent
\emph{Slack and distance.} First take $\ell=0$. The original $H_m$ has slack zero at each $k\le m$: the first $k$ vertices of $U$ form a clique and each tail vertex has exactly $\min(k,d_v)$ neighbours in it. All other slacks are nonnegative by graphicality. By \eqref{eq:msize}, all $U$ degrees remain at least $m$ and all $V$ degrees at most $m$; ties may be ordered with the $U$ vertices first. For $k\le m-T$, the $V$ decrements do not change the truncated tail sum (their decreased degrees are at least $m-T$); neither do $U$ decrements outside the leading $k$. Each ordered $U$ degree is no larger than before, and its maximum falls by at least $c$. Hence $s_k(D_j)\ge c$. For $m-T<k\le m$, every modified $U$ vertex belongs to the leading $k$, since its degree is at least $2m-\max(T,c+1)-c-1>m+T$ by \eqref{eq:msize}, while fewer than $m-T$ original $U$ degrees exceed $m+T$. Their total decrease is $A+j$; the tail loss is at most $j$. For $k>m$, all $U$ vertices are included, and the same bound holds because the leading $V$ sum cannot increase and the tail loss is at most $j$. Thus every slack is at least $c$.

Adding $\ell$ leaves and increasing $u_1$ by $\ell$ preserves the lower bound: $u_1$ is a maximum core degree (possibly tied), and for $k\le2m$ the added tail contribution $\ell$ cancels the leading increase $\ell$. For $k=2m+t$, the slack increases from that at $2m$ by $t(4m+t-3)$. The rank-one case can also be checked directly: positivity of all the degrees and $d_1\le n-1-c$ give
$$
s_1(D_j)=n-1-d_1\ge c.
$$
Thus $s_k(D_j)\ge c$ at \emph{all} ranks $1\le k\le n$. Furthermore, by Lemma~\ref{lem:slackdist}, we have
\begin{equation}\label{eq:constructdistance}
 \rho(D_j)\ge c+1\qquad(0\le j\le T).
\end{equation}

\medskip\noindent

\medskip\noindent
\emph{Upper bound on $g(D_0)$.}
We count the realizations of $D_0$ in three stages: first the edges incident to the designated leaves, then the edges within $U$ and within $V$, and finally the edges between $U$ and $V$.

\smallskip\noindent
\texttt{Leaf attachments.} Let $\mathcal L$ be the set of the $\ell$ designated leaves, and let $G$ be an arbitrary realization of $D_0$. The exceptional set is
\[
 X(G):=\mathcal L\setminus N_G(u_1).
\]
Since $d_G(u_1)=n-1-c$, we have $z:=|X(G)|\le c$. Every leaf outside $X(G)$ is adjacent to $u_1$. Thus the choice of $X(G)$ and of the unique neighbour of each of its members determines all edges incident to the designated leaves. The number of such choices is at most
\[
 \sum_{z=0}^{\min(c,\ell)}\binom{\ell}{z}(n-1)^z
 \le(c+1)n^{2c}.
\]
This is an upper bound because the neighbour choices need not be mutually consistent; in particular, two paired exceptional leaves must specify each other as neighbours.

Delete the designated leaves and write $F=G-\mathcal L$ for the remaining graph on $U\cup V$. For each core vertex $w\ne u_1$, let $t_w$ be the number of exceptional leaves adjacent to $w$, and put $t_{u_1}=0$. Then
\[
 \sum_{w\in U\cup V}t_w\le z,
\]
where the inequality may be strict if exceptional leaves are paired. Relative to the un-padded construction of $D_0$, the degree of $u_1$ in $F$ increases by $z$, while the degree of every other core vertex $w$ decreases by $t_w$. In particular, the core degrees are now fixed.

\smallskip\noindent
\texttt{Edges within $U$ and $V$.} Let $a$ be the number of missing edges within $U$ relative to a clique, and let $b$ be the number of edges within $V$. Write $S_U=\sum_{u\in U}d_F(u)$ and $S_V=\sum_{v\in V}d_F(v)$. Since every edge between $U$ and $V$ contributes equally to both degree sums,
\[
 S_U-S_V=2|E(F[U])|-2|E(F[V])|
 =m(m-1)-2(a+b).
\]
The corresponding difference in $H_m$ is $m(m-1)$. The deletion of the small clique decreases this difference by $A$, and the exceptional leaf attachments change it further, so
\[
 S_U-S_V=m(m-1)-A+z
 -\sum_{u\in U\setminus\{u_1\}}t_u+\sum_{v\in V}t_v.
\]
Equating these two expressions yields
\[
 2(a+b)=A-z+\sum_{u\in U\setminus\{u_1\}}t_u
 -\sum_{v\in V}t_v\le A.
\]
There are $2\binom m2=m(m-1)$ possible internal edge positions, each corresponding to a missing edge of the clique on $U$ or an inserted edge within $V$. Hence the number of choices of the internal edges is at most
\[
 \sum_{j=0}^{A/2}\binom{m(m-1)}j
 \le(A/2+1)(m^2+1)^{A/2}.
\]

\smallskip\noindent
\texttt{Edges between $U$ and $V.$} After the leaf attachments and the internal edges have been fixed, consider the $m\times m$ binary adjacency matrix $B=(b_{ij})$ between $U$ and $V$, defined by $b_{ij}=\mathbf 1_{\{u_iv_j\in E(F)\}}$. Its row sums $R_i$ and column sums $C_j$ are fixed by the remaining degree requirements:
\[
 R_i=d_F(u_i)-d_{F[U]}(u_i),\qquad
 C_j=d_F(v_j)-d_{F[V]}(v_j).
\]
We compare $B$ with the corresponding adjacency matrix $B^0$ of $H_m$, the upper triangular all-ones matrix with entries $b^0_{ij}=\mathbf 1_{\{i\le j\}}$ and margins $R_i^0=m-i+1$, $C_j^0=j$.

Let $a_i$ be the number of missing clique edges incident to $u_i$, and let $b_j$ be the number of internal $V$-edges incident to $v_j$. The prescribed margins of $B$ satisfy
\begin{align*}
 R_i-R_i^0&=-c\mathbf 1_{\{i\le c+1\}}
 +z\mathbf 1_{\{i=1\}}-t_{u_i}+a_i,\\
 C_j-C_j^0&=-t_{v_j}-b_j.
\end{align*}
For every $1\le k\le m$, the first $k$ rows include $u_1$, and $\sum_{i\le k}t_{u_i}\le z$. Thus
\begin{align*}
 \sum_{i\le k}(R_i-R_i^0)
 &=-c\min(k,c+1)+z-\sum_{i\le k}t_{u_i}
   +\sum_{i\le k}a_i\\
 &\ge -c\min(k,c+1)\ge -A,
\end{align*}
while $\sum_{j\le k}(C_j-C_j^0)\le0$.

For $1\le k<m$, consider the index cut between $k$ and $k+1$. Let $x_k$ be the number of deleted ones (relative to $B^0$) in the upper-right block, with $i\le k<j$, and let $y_k$ be the number of inserted ones in the lower-left block, with $j\le k<i$. The upper-right block of $B^0$ consists entirely of ones, and the lower-left block entirely of zeros. Subtracting the first $k$ column sums from the first $k$ row sums cancels the leading $k\times k$ block and gives
\[
 \sum_{i\le k}R_i-\sum_{j\le k}C_j=k(m-k)-x_k-y_k.
\]
Since $\sum_{i\le k}R_i^0-\sum_{j\le k}C_j^0=k(m-k)$, the prefix bounds imply
\begin{align*}
 x_k+y_k&=k(m-k)-\sum_{i\le k}R_i+\sum_{j\le k}C_j\\
 &=-\sum_{i\le k}(R_i-R_i^0)+\sum_{j\le k}(C_j-C_j^0)\\
 &\le A=:L.
\end{align*}
Thus, although the total number of entries that differ from $B^0$ need not be bounded by $L$, at most $L$ flipped entries cross any one index cut.

To count such matrices, associate to every flipped off-diagonal entry $(i,j)$ the interval $[\min(i,j),\max(i,j)]$. Give it type~I if it corresponds to a deleted upper-triangular entry ($i<j$), and type~II if it corresponds to an inserted lower-triangular entry ($i>j$). An interval crosses the cut at $k$ if its left endpoint is at most $k$ and its right endpoint is greater than $k$. The number of intervals crossing this cut is exactly $x_k+y_k$, so it is at most $L$.

Process the indices $1,\ldots,m$ from left to right. At index $k$, the active intervals are those crossing the preceding cut (none at $k=1$). Record which of these intervals terminate at $k$, the numbers of new intervals of each type starting at $k$, and whether the diagonal entry $(k,k)$ is deleted. There are at most $2^L$ choices for the terminating subset, at most $L+1$ choices for each of the two numbers of new intervals (these intervals cross the next cut), and two choices for the diagonal entry. Thus the number of possible records at each index is at most
\[
 \beta:=2^{L+1}(L+1)^2=2^{A+1}(A+1)^2.
\]
For definiteness, when encoding a matrix, label intervals by their opening index and type, with ties ordered by increasing closing index. To decode the records, create the specified number of new labelled intervals of each type at every index, and close precisely the intervals whose labels are specified in the termination record. The records therefore determine both endpoints and the type of every interval, as well as all diagonal deletions. This reconstructs $B$ uniquely from $B^0$. Counting even records that do not encode a valid matrix, there are at most $\beta^m$ possible matrices.

Multiplying the bounds for the three stages yields
\begin{equation}
g(D_0)\le(c+1)n^{2c}(A/2+1)(m^2+1)^{A/2}\beta^m.\label{eq:upper}
\end{equation}

\bigskip\noindent
\emph{Lower bound on $g(D_T)$.} Assign every middle index $T+1,\ldots,m-T$ to one of $T$ chains or to no chain. Chain $i$ starts at $i$, runs through its assigned indices in increasing order, and ends at $m-T+i$. Delete the diagonal edge at every chain index, and insert the backward cross edge $u_bv_a$ for successive indices $a<b$ of each chain. This decreases exactly the required $2T$ endpoint degrees. Distinct assignments yield distinct graphs: the inserted backward edges reconstruct each chain. Keeping the original leaf attachments yields
\begin{equation}
g(D_T)\ge(T+1)^{m-2T}.\label{eq:lower}
\end{equation}

\medskip\noindent
\emph{Fixed distance and excess $O((\log n)^2)$.} Choose an integer $c>C$, then choose an integer $T>\beta$. Put $\gamma=\log((T+1)/\beta)>0$. Choose $0<\varepsilon<\gamma/(2c+pT+1)$ and take $n=\lceil e^{\varepsilon m}\rceil$, so $\ell=n-2m\ge0$ eventually. Equations \eqref{eq:upper} and \eqref{eq:lower} imply
$$
\log\frac{g(D_T)}{g(D_0)}\ge\gamma m-2c\log n-O_{c,T}(\log m)>pT\log n
$$
for sufficiently large $m$. Some $j<T$ therefore satisfies $g(D_{j+1})/g(D_j)>n^p$. Since $D_{j+1}$ is a two-coordinate decreasing perturbation of $D_j$, $\bd^{--}(D_j)>n^p$. By \eqref{eq:excess}, the excess is $S=O_{C,p}((\log n)^2)$, and is even and nonnegative eventually. Sorting preserves counts and slack. Together with \eqref{eq:constructdistance}, this proves \eqref{eq:strong}.

\medskip\noindent
\emph{Uniform parameter bound.} To let $c$ grow, the preceding $O_{c,T}$ remainder cannot be treated as a uniform constant. Instead take the explicit integer $T=2\beta$. Taking base-two logarithms in \eqref{eq:upper} and \eqref{eq:lower} gives
\begin{equation}
\log_2\frac{g(D_T)}{g(D_0)}\ge m-E,
\label{eq:uniform}
\end{equation}
where, with $h=\lfloor\log_2 n\rfloor$,
\begin{align*}
E={}&2T\lceil\log_2(T+1)\rceil+2c(h+1)\\
 &+\lceil\log_2(c+1)\rceil+\lceil\log_2(A/2+1)\rceil\\
 &+(A/2)\lceil\log_2(m^2+1)\rceil.
\end{align*}
Here $\log_2((T+1)/\beta)>1$. The estimates for the slacks and counts hold for arbitrary integer parameters satisfying \eqref{eq:msize}, including parameters that grow with $n$. If $E\le m/2$, telescoping the $T$ successive ratios yields an index $j<T$ for which
\begin{equation}
\log_2\bd^{--}(D_j)\ge\frac{m}{2T},\qquad
\rho(D_j)\ge c+1.
\label{eq:uniformresult}
\end{equation}

\medskip\noindent
\emph{Growing distance without a sparsity restriction.} Take $m=\lfloor n/2\rfloor$, $\ell=n-2m$ and $c=\lfloor\sqrt h/2\rfloor$. Because $L=c^2+c$,
$$
\log_2 \beta=L+1+2\log_2(L+1)=h/4+O(\sqrt h+\log h).
$$
Thus $\beta\le\sqrt n$ eventually, $T\le2\sqrt n$, and $m>\max(T,c+1)+c+T+2$ for sufficiently large $n$. In the expression for $E$, the first term is $O(\sqrt n\log n)$ and the other terms together are $O((\log n)^2)$, so $E=o(m)$. In particular $E\le m/2$. As $m\ge n/3$, \eqref{eq:uniformresult} gives $\log_2\bd^{--}(D_j)\ge\sqrt n/12$ and $c+1>\sqrt h/2$. Equation~\eqref{eq:excess} ensures $S\ge0$ and even for sufficiently large $n$.

\medskip\noindent
\emph{Growing distance with polylogarithmic excess.} Fix $\delta>0$ and choose
$$
m=\lceil h^{1+\delta}\rceil,\qquad
c=\left\lfloor\tfrac12\sqrt{\delta\log_2 h}\right\rfloor,
\qquad \ell=n-2m.
$$
Then $\ell\ge0$ eventually, $c\ge1$ eventually, and
$$
\log_2 \beta=\tfrac\delta4\log_2 h+
 O_\delta(\sqrt{\log h}+\log\log h).
$$
It follows that $\beta\le h^{\delta/2}$ and $T\le2h^{\delta/2}$ eventually. These imply the same size condition on $m$. The first term of $E$ is $O_\delta(h^{\delta/2}\log h)$; the second is $O_\delta(h\sqrt{\log h})$; the remaining terms are $O_\delta((\log h)^2)$. Every one is $o(m)$ for fixed $\delta>0$. Applying \eqref{eq:uniformresult},
$$
\log_2\bd^{--}(D_j)\ge \tfrac14 h^{1+\delta/2},
\qquad c+1>\tfrac12\sqrt{\delta\log_2 h}.
$$
Finally $S=2m^2-4m-A-2j=O_\delta(h^{2+2\delta})$ is nonnegative and even eventually. This completes the proof of both growing-distance claims.
\end{proof}

\section{Discussion}
Theorem~\ref{th:main} disproves the existence of a common polynomial bound even within sparse $P$-stable simple degree-sequence regions in the upward convention, and complementation gives the corresponding conclusion in the downward convention. The construction provides regions with arbitrarily large necessary polynomial exponents, while each individual region remains $P$-stable. Theorem~\ref{thm:exact} gives a sparse construction directly in the downward convention, with every prescribed exponent $\alpha>2$ and asymptotic constant one. Theorem~\ref{thm:strong} establishes large downward perturbation ratios for individual graphic sequences at prescribed distances from non-graphic sequences. It does not assert $P$-stability of the regions containing these sequences.

Theorem~\ref{thm:repair} and Theorem~\ref{thm:strong} give complementary information. The former bounds distance to the non-graphic part of a region of prescribed excess when the downward perturbation ratio is sufficiently large. The latter shows that a lower bound on distance by any absolute constant does not give a uniform polynomial bound. There is no contradiction: the upper bound in Theorem~\ref{thm:repair} depends on $S$. In particular, a family at excess $O((\log n)^2)$ with downward ratios at least $n^\alpha$ for $\alpha>2$ has distance at most $O((\log n)^2)$, but the fixed-distance construction can exceed any prescribed constant in that same asymptotic regime. Whether distance can diverge while the excess remains $O((\log n)^2)$ and the ratio is superpolynomial is not settled by these results. The growing-distance construction permits excess $O((\log n)^{2+\eta})$ for every fixed $\eta>0$.

For fully graphic simple regions, Erd\H{o}s, Lippner, Nevo and Soukup \cite{full} establish a uniform $3n^{13}$ perturbation bound. The regions in Theorem~\ref{th:main} with necessary exponent greater than $13$ cannot be fully graphic, and distance from individual non-graphic sequences is not the same as full graphicality of a parameter region. Thus neither counterexample contradicts that result. None of the results here gives a lower bound on the mixing time of the switch chain.

\paragraph{AI disclosure:} During the preparation of this work, the authors used AI-assisted mathematical suggestions and draft derivations received via email correspondence from an unverified external source operating under the name "Tony Newton" (Newton Astro Labs) in order to explore preliminary conjectures and proof strategies. The authors on their own also used assistance from ChatGPT 6.2 Astra and Claude Opus 5.5. After using these inputs, the authors independently verified, derived, and edited all mathematical statements and content as needed and take full responsibility for the content of the published article.

\bibliographystyle{plain}

\end{document}